\documentclass[reqno]{amsart}

\usepackage[T1]{fontenc}

\usepackage{hyperref}
\hypersetup{
  colorlinks=true,
  citecolor=blue,
  linkcolor=red,
  urlcolor=black
}
\usepackage{tabularx} 
\usepackage{longtable}
\usepackage{varwidth}
\usepackage{enumitem}
\usepackage{subcaption}  

\usepackage{esint}
\usepackage{amssymb,centernot}
\usepackage{mathtools} 
\usepackage{tikz}
\usetikzlibrary{arrows.meta}

\makeatletter
\renewcommand{\@setauthors}{%
  \begingroup
  \trivlist
  \centering\footnotesize 
  \@topsep=30pt\relax
  \advance\@topsep by -\baselineskip
  \item\relax
  \makebox[0pt][r]{\MakeUppercase{Xin Fu}\hspace{0.5cm}}%
  AND%
  \makebox[0pt][l]{\hspace{0.5cm}\MakeUppercase{Zhonggan Huang}}%
  \endtrivlist
  \endgroup
}
\makeatother

\usepackage{pgfplots}
\usepackage{amsmath,amsthm}

\pgfplotsset{compat=1.18}

\usepackage{graphicx}
\usepackage{amsrefs,enumitem,pgfkeys}
\usepackage{soul}
\usepackage{dirtytalk}
\usepackage{mathrsfs}
\usepackage{MnSymbol,wasysym}
\usepackage{fancyhdr}
\usepackage{time}

\usepackage[margin=1.5in]{geometry}
 
\newcommand\restr[2]{{
  \left.\kern-\nulldelimiterspace 
  #1 
  \vphantom{\big|} 
  \right|_{#2} 
  }}

\usepackage{comment}
\newtheorem{theorem}{Theorem}
\newtheorem{lemma}[theorem]{Lemma}

\theoremstyle{definition}

\newtheorem{remark}[theorem]{Remark}

\newcommand{\cref}[1]{Corollary \ref{c.#1}}

\numberwithin{theorem}{section}
\numberwithin{equation}{section}

\newcommand{\Z}{\mathbb{Z}}
\newcommand{\R}{\mathbb{R}}

\newcommand{\C}{\mathbb{C}}

\newcommand{\T}{\mathbb{T}}

\usepackage{mathtools}

\newcommand{\dd}{~\mathrm{d}}

\newcommand{\bca}{\begin{cases}}
\newcommand{\eca}{\end{cases}}

\newcommand{\lma}{\left\{}
\newcommand{\rma}{\right\}}

\newcommand{\Fa}{{\mathcal{F}}}

\newcommand{\gd}{\nabla}
\newcommand{\rta}{\rightarrow}

\newcommand{\be}{\begin{equation}}
\newcommand{\ee}{\end{equation}}

\newcommand{\bt}{\begin{thm}}
\newcommand{\et}{\end{thm}}
\newcommand{\bc}{\begin{cor}}
\newcommand{\ec}{\end{cor}}
\newcommand{\bl}{\begin{lem}}
\newcommand{\el}{\end{lem}}
\newcommand{\norm}[1]{\left\lVert#1\right\rVert}

\newcommand{\normm}[1]{{\left\vert\kern-0.25ex\left\vert\kern-0.25ex\left\vert #1 
    \right\vert\kern-0.25ex\right\vert\kern-0.25ex\right\vert}}

\newcommand{\dist}{\operatorname{dist}}

\def\XXint#1#2#3{{\setbox0=\hbox{$#1{#2#3}{\int}$ }
\vcenter{\hbox{$#2#3$ }}\kern-.6\wd0}}

\usetikzlibrary{decorations.pathmorphing, arrows.meta, patterns}

\usepackage{marvosym}

\def\XXint#1#2#3{{\setbox0=\hbox{$#1{#2#3}{\int}$ }
\vcenter{\hbox{$#2#3$ }}\kern-.6\wd0}}

\begin{document}

\title[Generic No Flat Bands]{Absence of flat bands for generic periodic tensors}

\author{Xin Fu}
\address{Institute for Theoretical Sciences, Westlake University,
  Hangzhou 310024, China}
\email{1550862645cf@gmail.com}
\author{Zhonggan Huang}
\address{Institute for Theoretical Sciences, Westlake University,
  Hangzhou 310024, China}
\email{huangzhonggan@westlake.edu.cn}

\keywords{Periodic elliptic operators, Bloch--Floquet theory, flat bands,
absolute continuity, analytic perturbation theory, genericity.}
\subjclass{35P05, 35J15, 47A55}

\begin{abstract}
We show that for any uniformly elliptic periodic tensor there is a direction in which the perturbation for all but countably many scales enforces the corresponding periodic elliptic operator to have no flat bands. As a consequence, we show that the uniformly elliptic periodic tensors, of which the associated elliptic operator admits no flat bands, form a dense $G_\delta$ set in $L^\infty$ and $C^m$ topology for all $m\ge0$. We also append a reading guide to some related partial results with 577 numbered classes that are clustered into 16 proof strategies in a GitHub repository.
\end{abstract}

\maketitle

\section{Introduction}

Let $d\ge 2$ and $\T^d : = \R^d / \Z^d$ be the flat torus. Let $V \in L^\infty(\T^d)$ be a fixed potential. An admissible tensor is a measurable real symmetric matrix field $A$ on $\T^d$ such that for some $0< a<b<\infty$ there is
\be
\label{eq.ellipticity}
a I\le A(x) \le b I 
\ee
for almost every $x\in \T^d$. In this paper we address the non-existence of $L^2(\R^d)$ eigenfunctions to the elliptic operator $L_A : = - \textup{div}(A\gd) + V$ for generic $A$ and all $V$, where $A$ and $V$ are understood by periodic extensions.

We study the problem through Bloch theory and perturbation of operators. Write $$D = - i \gd.$$ For every Bloch phase $k\in \R^d / (2\pi \Z^d)$, we recall that the fibre $L_A(k)$ is defined as the corresponding self-adjoint operator on $L^2(\T^d;\C)$ of the following form
\be
\label{eq.fibre}
q_{A, k} (u,v) : = \int_{\T^d} A(D +k) u \cdot \overline{(D+k)v} + V u \overline{v} \dd x, \textup{ where }u,v \in H^1(\T^d;\C).
\ee
It is known (see \cite{MR3501794}*{Theorem 6.10}) that the existence of an $L^2(\R^d)$ eigenpair $(E, u)$ to the operator $L_A$ is equivalent to the existence of a \emph{flat band} $E$ that belongs to the spectrum of $L_A(k)$ for every phase $k\in \R^d / (2\pi \Z^d)$.

Let us now state our main theorems. First let us fix some notations. We denote $P$ to be a constant symmetric matrix to be determined. For every admissible $A$, we denote the admissible perturbation scales as 
\be
\label{eq.allowed.pert}
I_{A,P} : = \{s \in \R \;:\; A  + s P \textup{ is admissible}\}.
\ee
Note that for all $A$ and $P$, $I_{A,P}$ is an interval. If $P$ is positive semi-definite, then $I_{A,P}$ contains $[0,\infty)$.

\begin{theorem}
    \label{t.main}
    Let the potential $V$ and the tensor $A$ be admissible, and $A^s : = A + sP$ with $P$ being either the identity matrix $I$ or $e_1 \otimes e_1$ with $e_1 = (1,0,\dots,0)$.  Then the following set 
    \be
\label{eq.flatset}
\Fa_{A,P} : = \lma (s,E) \in I_{A,P} \times \R \;:\; E \in \sigma(L_{A^s}(0))\cap \sigma(L_{A^s}(\pi e_1))\rma
    \ee
is locally finite in $I_{A,P} \times \R $. In particular, the set of $s$ such that $L_{A^s}$ has a flat band is countable.

\end{theorem}

As an immediate corollary, we have the following no-flat-band theorem for generic tensors.  

\begin{theorem}
    \label{t.main2}
  Denote $\mathcal{A}$ as the collection of admissible tensors satisfying the ellipticity condition \eqref{eq.ellipticity} for some $a$ and $b$. The collection of admissible tensors $A$ that have no flat bands forms a dense countable intersection of relative open sets in $\mathcal{A}$ in the $L^\infty$ topology. For every $m\ge 0$, the same genericity result also holds in the $C^m$ topology of $\mathcal{A}\cap C^m$.
\end{theorem}

\begin{remark}
    Let us make a few remarks.
\begin{enumerate}
    \item Theorem \ref{t.main} and Theorem \ref{t.main2} prove \cite{MR3501794}*{Conjecture 6.13} for generic cases;
    \item The generic result is optimal in $L^\infty$ and $C^\alpha$ topology for $\alpha<1$ due to the construction of Filonov in \cite{filonov_second-order_2001}. The conjecture for an arbitrary admissible smooth tensor remains open;
    \item The orthogonal projection of $\Fa_{A,P}$ onto $I_{A,P}$ may not be locally finite. See Appendix \ref{appendix.density.filonov} for details. The construction follows from Filonov's  work. Locally finiteness of the projection under smoothness assumption on $A$ is not known;
    \item We also append a few partial results with 577 numbered classes, which are clustered into 16 proof strategies.
   Each {class} records a set of hypotheses on the tensor, the energy, or a parameter family, together with the conclusion those hypotheses
support. For example, a criterion may exclude flat bands at all energies,
on a specified interval, or for generic parameter values. Classes may
overlap and may use more than one proof strategy.  See Appendix \ref{appendix.no-flat-band-guide} for the guide to the partial results.
\end{enumerate}
\end{remark}

\subsection{Prior work}\label{sec:prior-work}

Thomas's method of complex quasimomentum gives absolute continuity of the periodic operator $-\operatorname{div}(A\nabla )+V$ for constant $A$ and bounded $V$ \cites{Thomas,MR3501794}. For variable smooth principal coefficients $A$,  absolute continuity was proved in $d=2$ by Shargorodsky and Sobolev \cite{ShargSob}, and in $d\geq 3$ by 
Friedlander \cite{Friedlander} under an additional symmetry assumption. Absolute continuity for arbitrary smooth periodic principal coefficients remains part of the conjecture formulated in \cite{MR3501794}*{Conjecture~6.13}. In the case $V=0$, Armstrong, Kuusi, and Smart \cite{AKS}*{Theorem~1.5 and discussion} and Duerinckx and Gloria \cite{DG}*{Theorem~1.1(i)} exclude eigenvalues near the bottom of the spectrum for bounded uniformly elliptic periodic tensors. At low coefficient regularity, Filonov constructed a periodic divergence-form example with a compactly supported eigenfunction \cite{filonov_second-order_2001}.

Genericity results also arise in related settings. S.~Sivaji Ganesh and Tewary perturb periodic principal coefficients to split multiple Bloch eigenvalues at a prescribed phase and to obtain simplicity at internal spectral edges \cite{GT}. Their conclusions concern multiplicities within a fiber. On a finite normal Riemannian cover, Zelditch's generic-metric theorem separates inequivalent real symmetry sectors under a dimension hypothesis \cite{Zelditch}*{Theorem~A}. The two sectors of the double torus cover in the first coordinate give the periodic and antiperiodic boundary conditions used here. For a discrete analogue, Faust and Kachkovskiy prove generic absence of flat bands under site-potential perturbations of connected periodic graph operators \cite{FaustKach}. We also refer to \cite{faust_rare_2025} for the case of variable edge weights.

The analysis of eigenvalue branches in a singular limit has precedents in work of Hillairet and Judge. They identify the limits of branches of asymptotically separable forms in \cite{HJ11}*{Theorem~13.1} and use a nonintegrable differential estimate to identify branch limits in \cite{HJ18}*{Theorems~7.9--7.10}. In their work on ellipses, disjoint limiting values separate the analytic branches of opposite parity outside a countable parameter set \cite{HJ26}*{Theorems~6.1--6.2}.

\subsection*{Ideas of the proof} For every admissible tensor $A$ and bounded potential $V$, Theorem~\ref{t.main} compares the fibre spectra at two Bloch phases, $0$ and $\pi e_1$ (periodic and antiperiodic), along the path $A+sP$. For $P=I$, the rescaled limiting operator as $s\rightarrow \infty$ is the Bloch Laplacian at the corresponding phase. For $P=e_1\otimes e_1$, the Fourier sign estimate \eqref{eq.apply.Sr.ur} shows that the limit of each rescaled eigenvalue branch belongs to the spectrum of the one-dimensional Bloch Laplacian $(D_1+k_1)^2$ in the $x_1$-direction. In both cases, the limiting spectra at the two phases are disjoint, so an analytic branch at one phase cannot coincide with the other one. Only finitely many branches enters any compact parameter-energy window, and each pair from opposite phases intersect finitely many times. Thus, the common spectral pair $(s,E)$ are locally finite, and flat bands can occur for at most countably many $s$.

\subsection*{AI use declaration} The mathematical results in this paper are obtained through multiple
rounds of discussion with OpenAI ChatGPT 6.2 Sol and Astra. The paper itself, except for the appendices, is completely written by the human authors after careful review and reorganizations of the AI outcomes.  We refer to \cite{fu_huang_lean_no_flat_band} for the lean codes. Both authors are fully responsible for the accuracy and integrity of the manuscript.

\subsection*{Lean formalization} All the proofs, except for those in the appendices, are lean formalized with no sorries. The formalization is carried out with the help of OpenAI ChatGPT 6.2 Sol and Astra.

\subsection*{Acknowledgements} Z.~H. acknowledges the helpful discussions with Zhongwei Shen. 

\section{Proof of the Theorems}
Fix a phase $k\in \R^d/(2\pi\Z^d)$ and a constant symmetric matrix $B$. Let $A^s = A + s B$ and $V^s = V + sW$ be an affine path, where $A$ is an admissible tensor and $W$ is another bounded periodic potential. Denote 
$$
I_{A} : = \{s\in \R \;:\; \exists a>0, \ A^s(x) \ge a I \textup{ for almost every }x\in \T^d\},
$$
which is a nonempty open interval, possibly unbounded.  Let $$q_{A^s,k} = q_{A,k} + s \beta$$ be the corresponding fibre form as defined in \eqref{eq.fibre} on $H^1(\T^d;\C)$, and $L_{s}$ the associated operator for $s \in I_A$.  Note that $\beta$ is the form associated with the tensor $B$ and potential $W$, and it takes the form
\[
\beta(u,v) = \int_{\T^d} B(D+k) u \cdot \overline{(D+k) v} + W u \overline{v}\dd x.
\]
For brevity, we write $a(u)=a(u,u)$ for a form $a$.

\begin{lemma}
    \label{l.analytic.branch}
    Fix a phase $k$ and we will omit this notation in the lemma. There exist real-analytic functions on the entire interval $I_A$ 
    \[
    \lambda_j: I_A \rta \R, \quad u_j : I_A \rta H^1(\T^d) \ \textup{ for }j\ge 1,
    \]
    such that for all $s \in I_A$, the numbers $\{\lambda_j(s)\}_{j\ge 1}$ (counted with multiplicity) enumerates the eigenvalues for the operator $L_{s}$, and the corresponding eigenfunctions $\{u_j(s)\}_{j\ge1}$ form an orthonormal basis in $L^2(\T^d)$. Moreover, there is 
    \be
\label{eq.derivative.eigenbranch}
\lambda_j'(s) = \beta(u_j(s)).
    \ee
    If $\beta$ is always nonnegative, then for every compact interval $J \subset I_A$ and every $R \in \R$, the following number
    \be\label{eq.finite.number}
    \#\{j\ge 1 \;:\; \lambda_j(s) \le R \textup{ for some }s \in J\}
    \ee
    is finite.
\end{lemma}

\begin{proof}

This lemma is an immediate consequence of Kato-Rellich theorem and the simple adaptations \cites{rellich_storungstheorie_1937,kato_perturbation_1995}. To be more specific, for $M>0$ we consider the form given by
$$
q_z(u) + M \norm{u}_{L^2}^2 : = q_{A,k}(u) + z \beta(u) + M \norm{u}_{L^2}^2.
$$
Note that for complex $z= s + i\eta $ such that $s \in J$ for some compact subset $J \subset  I_A$ and $|\eta|< 1$, by choosing $M = M(V,J)>0$ large enough, the family of forms $q_z + M$ is analytic of type (a):
\begin{itemize}
    \item (Analytic)  $q_z + M$ is affine in $z$;
    \item (Closed) $\textup{Re}~q_z + M$ is equivalent to $\norm{u}_{H^1}^2$ when $M$ is chosen so large that may depend on the size of $V$ and $J$;
    \item (Sectorial) the imaginary part of $q_z + M$ is $\eta \beta$, which is bounded by a constant multiple of the real part of $q_z + M$. 
\end{itemize}
By \cite{kato_perturbation_1995}*{Ch. VII, Theorem 4.2}, we know that the associated family of operators $L_z +M$ is of type (B). By \cite{kato_perturbation_1995}*{Ch. VII, Theorem 3.9} and \cite{kato_perturbation_1995}*{Ch. VII, Remark 4.22}, we obtain the existence of the analytic eigenpairs $(\lambda_j(s), u_j(s))$ for $s\in J$ as in the statement of the lemma by subtracting off the addition $M$. Note that the choice of $(\lambda_j(s), u_j(s))$ is independent of the range of choice $s\in J$ by the unique continuation principle of analytic functions. This establishes the existence of the analytic family $(\lambda_j(s), u_j(s))$ in the whole interval $I_A$. 

Also note that the analyticity in $H^1(\T^d)$ (instead of merely in $L^2(\T^d)$ as obtained from \cite{kato_perturbation_1995}*{Ch. VII, Theorem 3.9}) comes from the formula
\[
u_j(s) = (\lambda_j(s) + M) (L_s + M)^{-1} u_j(s),
\]
where the analyticity of $(L_s + M)^{-1}$ comes from \cite{kato_perturbation_1995}*{Ch. VII, Theorem 4.2}.

By differentiating $\lambda_j(s) = q_s (u_j(s))$ we obtain
\[
\begin{split}
    \lambda_j'(s) &= \beta(u_j(s)) + 2 \textup{Re}~q_s(u_j(s), u_j'(s))\\
    &= \beta(u_j(s)) + 2 \lambda_j(s) \textup{Re}~\langle u_j(s), u_j'(s)\rangle_{L^2}\\
    &= \beta(u_j(s)),
\end{split}
\]
where $\langle u_j(s), u_j'(s)\rangle_{L^2}$ vanishes because $u_j(s)$ is unit in $L^2$-norm. If  $\beta \ge 0$ and then $\lambda_j(s)$ are monotone nondecreasing functions in $s$, which shows the finiteness of \eqref{eq.finite.number} by the compactness of the resolvent of $L_s + M$.
\end{proof}

For the one-entry perturbation in Theorem \ref{t.main}, the added form is 
\be
\label{eq.perturb.one.entry}
\theta_k(u,v):= \langle e_1\cdot(D + k) u, e_1 \cdot (D+k)v \rangle_{L^2}.
\ee

\begin{lemma}
    \label{l.slopes}
  Fix a phase $k$.  Let $h$ be a Hermitian form on $H^1(\T^d)$ such that 
  \be\label{eq.equivalentform}
  c \norm{u}_{H^1}^2\le h(u) \le C \norm{u}_{H^1}^2
  \ee
  for some $C, c >0$. If $\lambda(s)$ is an analytic eigenvalue branch of $h + s \theta_k$ for $s>0$ associated with a locally analytic normalized eigenvector $u(s)$ in $H^1(\T^d)$, then
  \[
  \lim_{s\rta \infty} \frac{\lambda(s)}{s} \in \Sigma_k : = \{(2\pi n_1 + k_1)^2 \;:\; n_1 \in \Z\}.
  \]
\end{lemma}

\begin{proof}
Set $r = 1/s$ and $\mu(r) = r \lambda (1/r)$. This shows that by rescaling
\be
\label{eq.rescaled}
\theta_k(u(r), v) + r h(u(r),v) = \mu(r) \langle u(r),v \rangle_{L^2}, 
\ee
for all $v \in H^1(\T^d)$. Testing $v= u(r)$ gives $\mu(r)\ge 0$, and differentiating $r$ in \eqref{eq.rescaled} gives, by Lemma \ref{l.analytic.branch}, $\mu'(r) = h(u) >0$. Thus $\mu(r)$ has a finite limit $\mu_0$ as $r \downarrow 0$. In particular
\[
\lim_{s\rta \infty} \frac{\lambda(s)}{s}  = \mu_0 \ge 0
\]
is a finite value.

It then suffices to show that $\mu_0 \in \Sigma_k$. As $\Sigma_k$ is closed and discrete, if $\mu_0\notin \Sigma_k$, there are $\delta,r_0>0$ such that 
\[
\dist(\mu(r), \Sigma_k) \ge \delta >0
\]
for all $0<r<r_0$.

Now, let us denote $\omega_n : = (2\pi n_1 + k_1)^2$. For $v\in H^1(\T^d)$, define the linear operator 
\be\label{eq.Sr}
 S_r v(x) : = \sum_{n\in\mathbb Z^d}\textup{sign}(\omega_n - \mu(r))\,\hat v_n\,e^{2\pi i n \cdot x},
\ee
where $\hat v_n=\int_{\mathbb{T}^d} v(x) e^{-2\pi i n \cdot x} \,\mathrm{d} x$ denotes the $n$-th Fourier coefficient of $v$.
Note that the factors $\textup{sign}(\omega_n - \mu(r))$ are either $1$ or $-1$ due to the positive distance. This shows that $S_r$ is an isometry on $H^1(\T^d)$.

Applying $v = S_r u(r)$ in \eqref{eq.rescaled}, we obtain
\be
\label{eq.apply.Sr.ur}
\begin{split}
    -r\,h(u,S_r u)
&= \theta_k(u, S_r u)
   - \mu(r)\langle u,S_r u\rangle \\
&= \sum_{n\in\Z^d}
   \bigl(\omega_n-\mu(r)\bigr)\textup{sign}(\omega_n - \mu(r))\,|\hat u_n|^2 \\
&= \sum_{n\in\Z^d}
   |\omega_n-\mu(r)|\,|\hat u_n|^2\\
   &\ge \delta,
\end{split}
\ee
where we have used the fact that the associated $L^2$-operator of the form $\theta_k$ acts on $e^{2\pi i n\cdot x}$ by multiplying $\omega_n$.

On the other hand, by the isometry of $S_r$ and \eqref{eq.equivalentform},
\[
- r h(u, S_r u) \le r \sqrt{C/c} h(u) = r\sqrt{C/c}\mu'(r).
\]
This, combined with \eqref{eq.apply.Sr.ur}, contradicts the finiteness of the limit $\mu_0$. This finishes the proof.

\end{proof}

\begin{proof}[Proof of Theorem \ref{t.main}]
    Let us first denote, for either $P = I$ or $P = e_1 \otimes e_1$, the two branches 
    \[
    \lambda_j[k](s) 
    \]
    as the $j$-th eigenvalue of the fibre operator $L_{A^s}(k)$. By Lemma \ref{l.analytic.branch}, $\lambda_j[k](s)$ and their corresponding eigenvectors can be chosen to depend real-analytically on $s$.

    For each fixed $j\ge 1$, denote $\mu_1(s) : = \lambda_j[0](s)$ and $\mu_2(s) : = \lambda_j[\pi e_1](s)$. Let us first show that $\mu_1(s) - \mu_2(s)$ is nonconstant in the case $P = e_1\otimes e_1$. This is immediately obtained by applying Lemma \ref{l.slopes} and the fact that $\Sigma_{0} \cap \Sigma_{\pi e_1} = \emptyset$.

    For the case $P = I$, we take $s>0$ and $t = s/(1+s)$. Multiplying the fibre form \eqref{eq.fibre} by $1-t$ gives the fibre coefficient $(1-t)A + t I$ and potential $(1-t)V$.  At $ t = 1 $, the operator becomes exactly the Bloch Laplacian, which is know to have spectrum $4|n|^2 \pi$ at phase $k=0$ and $(4|n|^2+4n_1+1)\pi^2$ at $\pi e_1$ respectively. The two sets of spectra are disjoint and therefore $\mu_1(s) - \mu_2(s)$ is nonconstant.

    For either cases of $P$, we denote 
    \[
    J \subset I_{A,P}
    \]
    to be any compact set, and $K\subset \R$ to be any compact energy window.  By Lemma \ref{l.analytic.branch}, there are at most finitely many labels of branches enter the energy window $K$, and in that energy window the branch difference $\mu_1(s) - \mu_2(s)$ has isolated and hence finitely many zeros due to analyticity. This proves the theorem.
\end{proof}

\medskip

\begin{proof}[Proof of Theorem \ref{t.main2}]

Let $N \ge 1$ and denote $F_N\subset \mathcal{A}$ to be the set of admissible tensors with a flat energy in $[-N,N]$. To see that $F_N$ is relatively closed, we take a sequence $A_j \in F_N$ that converge to $A\in \mathcal{A}$ in $L^\infty$ or in a stronger topology $C^m$ for some $m\ge 1$. After passage to a subsequence the corresponding energies $E_j \rta E\in [-N,N]$. It suffices to show that $E\in \sigma(L_A(k))$ for all phase $k$.

For any fixed phase $k$, choose $M = \norm{V}_\infty+1$ and define the form $Q_A : = q_{A,k} + M \langle\cdot,\cdot\rangle_{L^2}$. Define $Q_{A_j}$ similarly. Note that by the uniform convergence property there is
\[
|Q_{A_j}(u) - Q_A(u)| \le C \norm{A_j-A}_\infty Q_A(u), \ \textup{ for all }u \in H^1(\T^d).
\]
By the min-max principle of eigenvalues, we obtain that the $m$-th eigenvalue of the fibre operator $L_{A_j}(k)$ satisfies
\[
  \bigl|\lambda_m(A_j,k)-\lambda_m(A,k)\bigr|
  \le C\norm{A_j-A}_\infty\bigl(\lambda_m(A,k)+M\bigr)
  \longrightarrow 0
  \qquad \text{as } j\to\infty.
\]
Let $m_0>0$ be so large that $\lambda_{m_0}(A,k) > N+1$, then by the above inequality, the order indices $m_j$ of $E_j$ must be bounded by $m_0$. This shows that after passage to a subsequence, one can fix the orders of $E_j$ by some $m_\ast < m_0$, and that 
\[
\lambda_{m_\ast}(A,k) = \lim_{j\rta\infty} \lambda_{m_\ast}(A_j,k)=\lim_{j\rta\infty} E_j = E,
\]
which shows that $E\in \sigma(L_A(k))$.

The theorem is proved by combining the perturbation result in Theorem \ref{t.main}.    
\end{proof}

\appendix

\section{Some related results}

\subsection{Density of flat-band perturbations using Filonov's construction}
\label{appendix.density.filonov}
Let \(P=e_1\otimes e_1\), where \(e_1=(1,0,0)\).
We construct a single bounded, $C^\alpha$ with $\alpha<1$, uniformly elliptic,
\(\mathbb Z^3\)-periodic tensor \(A\) such that
\(-\nabla\cdot((A+sP)\nabla)\) has a flat energy for every
\(s\in\mathbb Q\cap(0,1)\).

\smallskip\noindent
\emph{Step 1. Choose a compactly supported eigenfunction.}
By {Filonov's construction} \cite{filonov_second-order_2001},
there exist a bounded, real symmetric, uniformly elliptic tensor \(B\)
and a nonzero compactly supported weak solution \(u\in H^1(\mathbb R^3)\)
of
\[
  -\nabla\cdot(B\nabla u)=E_*u.
\]
After translating and rescaling the spatial variable, we may assume that
\(\operatorname{supp}u\) lies strictly inside the unit ball.
Multiplying \(B\) and \(E_*\) by the same positive constant, we may
also assume that \(B\ge 2I\). Testing the equation with \(u\) gives
\[
  E_*\|u\|_{L^2(\mathbb R^3)}^2
  =\int_{\mathbb R^3}B\nabla u\cdot \overline{\nabla u}\,dx
  \ge 2\|\nabla u\|_{L^2(\mathbb R^3)}^2>0,
\]
since a nonzero compactly supported function cannot be constant
on \(\mathbb R^3\).

\smallskip\noindent
\emph{Step 2. Reserve one ball for each rational parameter.}
Enumerate \(\mathbb Q\cap(0,1)=\{s_1,s_2,\ldots\}\).
Inside the unit cell \(Q=(0,1)^3\), choose balls
\(U_j=B(x_j,r_j)\) with pairwise disjoint closures contained in \(Q\)
and with \(r_j\to0\). Define
\[
  A(x)=
  \begin{cases}
    \displaystyle B\!\left(\frac{x-x_j}{r_j}\right)-s_jP,
      & x\in U_j,\\[6pt]
    2I, & x\in Q\setminus\bigcup_{j\ge1}U_j,
  \end{cases}
\]
and extend \(A\) periodically to \(\mathbb R^3\).
Since \(0\le P\le I\) and \(0<s_j<1\), we have
\(B-s_jP\ge 2I-s_jI\ge I\) on every ball.
The boundedness of \(B\) also gives a uniform upper bound for \(A\).

\smallskip\noindent
\emph{Step 3. Verify flatness at the prescribed parameter.}
Fix \(j\). At \(s=s_j\), the coefficient on \(U_j\) is exactly
\[
  A(x)+s_jP=B\!\left(\frac{x-x_j}{r_j}\right).
\]
Set \(u_j(x)=u((x-x_j)/r_j)\) on \(U_j\) and extend it by zero.
Changing variables in the weak equation for \(u\) gives
\[
  -\nabla\cdot\bigl((A+s_jP)\nabla u_j\bigr)
  =\frac{E_*}{r_j^2}\,u_j.
\]
This identity holds across the boundary of \(U_j\) because \(u_j\)
vanishes in a neighborhood of that boundary. It also vanishes near
\(\partial Q\), so its restriction to \(Q\) is a nonzero eigenfunction
for every quasiperiodic boundary phase. Hence \(E_*/r_j^2\) is a flat
energy at \(s=s_j\). Since the parameters \(s_j\) exhaust
\(\mathbb Q\cap(0,1)\), the exceptional set is dense in \((0,1)\).

\subsection{Guide to the partial results of the conjecture}
\label{appendix.no-flat-band-guide}

Consider \(L_A=-\nabla\cdot(A\nabla)\) on \(\mathbb R^3\), where \(A\)
is real symmetric, uniformly elliptic, and \(\mathbb Z^3\)-periodic.
We are particularly interested in tensors whose entries are trigonometric
polynomials. For a Bloch phase \(k\), let \(H_A(k)\) denote the operator
on one period cell with boundary multiplier \(e^{ik\cdot n}\) under
translation by \(n\in\mathbb Z^3\). A flat energy belongs to every
Bloch fibre. Thus, to exclude a given energy \(E\), it suffices to find
one phase \(k\) for which \(E\) is absent from the spectrum of \(H_A(k)\).
The phase may depend on \(E\). We refer to \cite{fu_huang_lean_no_flat_band} for the full record of the partial results. The full lean formalization of these partial results will be posted here later.

{\emph{How to use the guide.}}
First specify the tensor, which coefficients are fixed, and the energy
range of interest. For a fixed tensor, begin with the low-energy bound
in~01 and check for a symmetry or separation of variables in~02--03.
If a high-energy estimate is available, use~11 to examine the remaining
bounded interval. If a coefficient can vary, consult~13. Theorem~\ref{t.main} is
an example of this last strategy: varying one diagonal entry excludes
all flat energies outside a countable set of parameter values. Deciding
whether a particular parameter is exceptional requires a further test.

{\emph{Contents and choice of strategy.}}
The table groups the criteria by the main idea of the proof. Several
entries can apply to the same tensor.

\begingroup
\small
\renewcommand{\arraystretch}{1.15}
\begin{longtable}{@{}p{0.06\linewidth}p{0.30\linewidth}p{0.55\linewidth}@{}}
\hline
\textbf{No.} & \textbf{Proof strategy} & \textbf{When to use it} \\
\hline
\endfirsthead
\hline
\textbf{No.} & \textbf{Proof strategy} & \textbf{When to use it} \\
\hline
\endhead
\hline
\endfoot

01 & Bottom of the spectrum
   & Use ellipticity and the first fibre eigenvalues to obtain an
     explicit low-energy interval for a given tensor. \\

02 & Exact geometry and symmetry
   & Look for an invariant direction, a reflection, or a change of
     coordinates that reduces the operator to a known case. \\

03 & Separation of variables
   & Check whether the transverse modes remain independent throughout
     one period. If they do, compare the allowed Bloch phases in the
     resulting lower-dimensional problems. \\

04 & Avoiding simultaneous resonances
   & Vary a transverse phase so that the relevant modes cannot all
     resonate at the same energy. This can exclude a high-energy tail. \\

05 & A signed estimate at a complex phase
   & Use a complex Bloch phase when the imaginary part of the fibre
     equation can rule out a nonzero solution. \\

06 & Real phases and Fourier modes
   & When the Fourier modes split into identifiable groups, vary a real
     phase and test whether every eigenvalue branch through \(E\) moves
     away from it. \\

07 & Perturbation of a controlled operator
   & Begin with a fibre whose inverse can be estimated. Compare the
     remaining principal coefficients with that estimate to determine
     the energy range on which invertibility persists. \\

08 & Optical action in a fast period
   & For a rapidly varying coefficient, compare the phases accumulated
     by different modes over one short period. Exact or approximate
     agreement gives different ranges of exclusion. \\

09 & Several interacting scales
   & When several length scales are present, estimate the error at
     each scale and check whether the combined error preserves the
     spectral separation. \\

10 & Short paths between Fourier modes
   & Use finite Fourier support to determine which modes can interact
     after a small number of steps. Sparse interactions or cancellations
     can enlarge a certified energy interval. \\

11 & Certified gaps of Bloch fibres
   & For each part of a target interval, find a phase with a gap in
     the full fibre spectrum. If these gaps cover the interval, it
     contains no flat energy. \\

12 & Transmission across a cell
   & Follow boundary values and fluxes from one face to the opposite
     face. Test whether a solution at \(E\) can satisfy the required
     Bloch boundary condition. \\

13 & Variation of a coefficient
   & Follow eigenvalues along a parameter family such as
     \(A+s e_1e_1^{\mathsf T}\). Separation of two fibre spectra can
     give all-energy exclusion outside an exceptional set of parameters. \\

14 & Constraints on a persistent eigenspace
   & At a candidate energy, use phase derivatives, symmetry, or current
     identities to test whether an eigenspace can persist as the phase
     varies. \\

15 & Spectral averages
   & Use heat, wave, or spectral-measure estimates when direct control
     of individual branches is difficult. A flat energy produces an
     atom in the density-of-states measure. \\

16 & Spatial observation
   & Use estimates on the mass of a solution in an observation region,
     or on its independent boundary data in large cells, to exclude
     a flat energy under the stated geometric hypotheses. \\
\end{longtable}
\endgroup

For example, suppose strategy~04 excludes all \(E\ge E_*\) for a fixed
tensor. It then suffices to use~01 and~11 to cover \([0,E_*]\) for
that same tensor. This illustrates how a low-energy bound, a calculation
on a bounded interval, and a high-energy estimate can together establish
an all-energy conclusion.

\bibliographystyle{plainnat}
\bibliography{ref}

\end{document}